\documentclass[11pt,a4paper]{article}
\usepackage[DIV=11]{typearea}
\usepackage[english]{babel}
\usepackage[utf8x]{inputenc}
\usepackage{hyperref}
\usepackage{amsmath}
\usepackage{amssymb}
\usepackage{amsfonts}
\usepackage{amsthm}
\usepackage{amscd}
\usepackage{mathdots}
\usepackage{tikz}
\usepackage{pgfplots}
\usetikzlibrary{positioning}
\pgfplotsset{compat=1.8}
\usepackage{subfig}
\usepackage{fancyhdr}
\usepackage[noblocks]{authblk}
\usepackage{verbatim}
\makeatletter
\def\revddots{\mathinner{\mkern1mu\raise\p@
\vbox{\kern7\p@\hbox{.}}\mkern2mu
\raise4\p@\hbox{.}\mkern1mu\raise7\p@\hbox{.}\mkern1mu}}
\makeatother

\theoremstyle{plain}% default
\newtheorem{thm}{Theorem}[section]

\newtheorem{prop}[thm]{Proposition}

\theoremstyle{definition}

\theoremstyle{remark}

\newcommand{\Ext}{\mathrm{Ext}}

\newcommand\blfootnote[1]{%
  \begingroup
  \renewcommand\thefootnote{}\footnote{#1}%
  \addtocounter{footnote}{-1}%
  \endgroup
}
\title{On the Muić conjecture II--the structure of the big theta lift} 
\author{M. Hanzer}
\affil{Department of Mathematics, Faculty of Science, University of Zagreb}
\date{}

\begin{document}

\maketitle

\begin{abstract}
Let $F$ be a non-archimedean local field of characteristic zero. We study theta correspondence for (complex) representations of symplectic--even orthogonal dual reductive pairs over $F;$ more specifically, the big theta lifts. This is the sequel of the previous article "On the Muić conjecture--the irreducibility of the big theta lift" where we have described when the big theta lift of a tempered representation $\pi$ is reducible in terms of the L-parameter of $\pi.$ Now, in this very short note we prove that, when reducible, the length of this big theta lift equals two and we describe the irreducible subquotients.\blfootnote{\hspace{-1.8em}MSC2010: Primary 22E50, Secondary 11F27 \newline Keywords: theta correspondence; big theta lift; discrete series representation, tempered representation}
\end{abstract}

\section{The structure of the big lift}
Let $F$ be a non-archimedean local field of characteristic zero. We study theta correspondence for (complex) representations of symplectic--even orthogonal dual reductive pairs over $F;$ more specifically, the big theta lifts of tempered representations. We keep all the notation from \cite{Hanzer_conj_Muic_I} and recall the main results for (ir)reducibility of big theta lift of the tempered representations for $l>0$ (meaning the lifts are on the groups of smaller rank;  the lifts on the groups of the larger rank are always irreducible by Corollary 3.9 of \cite{Hanzer_conj_Muic_I}).

\begin{prop}[Proposition 3.12 of \cite{Hanzer_conj_Muic_I}]
\label{temp_even}
Assume that  $T$ is an irreducible tempered representation of $G_n$ and $l>0$ such that $\Theta_{l}(T)\neq 0.$  If the multiplicity of $\chi_V\otimes S_{l}$ in $\phi_T$ is even, $\Theta_{l}(T)=\theta_l(T);$ i.e.~$\Theta_{l}(T)$ is irreducible. 
\end{prop}

We also have
\begin{prop}[Proposition 3.11 of  \cite{Hanzer_conj_Muic_I}]
\label{temp_odd}
Assume that  $T$ is an irreducible tempered representation of $G_n$ and $l>0$ such that $\Theta_{l}(T)\neq 0.$ Note that the multiplicity of $\chi_V\otimes S_{l}$ in $\phi_T$ is then always positive. If the multiplicity of $\chi_V\otimes S_{l}$ in $\phi_T$ equals one, $\Theta_{l}(T)=\theta_l(T).$ On the other hand, if this multiplicity  is odd, but greater than one, $\Theta_{l}(T)$ is reducible. 
\end{prop}

Thus, we want to analyze  $\Theta_{l}(T)\neq 0$ when the multiplicity of $\chi_V\otimes S_{l}$ in $\phi_T$ is odd, but greater than one.
\subsection{$k\ge 3.$}
Let the multiplicity of $\chi_V\otimes S_k$  in $\phi_T$ be equal to $2l+1,\;l\ge 1.$ 

\begin{prop}
\label{structure_big_theta_k3}
Let the multiplicity of $\chi_V\otimes S_k$  in $\phi_T$ be equal to $2l+1,\;l\ge 1.$ 
 The length of $\Theta_k(T)$ equals two, with the unique irreducible quotient, as is known, to be $\theta_k(T)$ and a unique irreducible subrepresentation to be $\theta_k(T)'$ which is an irreducible tempered representation whose L-parameter can be expressed as follows: $\phi_{\theta_k(T)'}=\phi_{\theta_k(T)}$ and the signs on each summand in $\phi_{\theta_k(T)}$ for $\theta_k(T)$ and $\theta_k(T)'$ coincide, except for $2l\chi_W\otimes S_k,$ where they are opposite.
\end{prop}

\begin{proof}
For a moment we will assume that the multiplicity of $\chi_V\otimes S_{k-2}$  in $\phi_T$ equals 1.

  We prove the claim of this Proposition by induction over $l;$  we denote
  $T=T_{l}.$ 
  \smallskip

\noindent \textbf{The basis of the induction}\\ 
So, we start by assuming that $l=1,$ so that $T=T_1.$ We have $T_1=\delta[\chi_V\nu^{-\frac{k-1}{2}},\chi_V\nu^{\frac{k-1}{2}}]\rtimes T_0;$ this defines $T_0.$  Thus,
  \begin{equation}
  \label{T_1_embedding}
  T_1=\delta[\chi_V\nu^{-\frac{k-1}{2}},\chi_V\nu^{\frac{k-1}{2}}]\rtimes T_0\hookrightarrow \nu^{\frac{k-1}{2}}\times \delta[\chi_V\nu^{-\frac{k-1}{2}},\chi_V\nu^{\frac{k-3}{2}}]\rtimes T_0.
  \end{equation}
The first step is to prove that $\theta_k(T_1)$ appears with multiplicity one in the composition series of $\Theta_k(T_1).$ To that end,
 we prove that the representation $\delta[\chi_V\nu^{-\frac{k-1}{2}},\chi_V\nu^{\frac{k-3}{2}}]\rtimes T_0$ is irreducible. We can write
  \begin{equation}
  \label{T_0_embedding}
  T_0\hookrightarrow \prod \delta[\rho\nu^{-\frac{a-1}{2}},\rho\nu^{\frac{a-1}{2}}]\rtimes T_{00},
  \end{equation} where $T_{00}$ is a square-integrable representation such that $\chi_V\otimes S_{k-2}\oplus \chi_V\otimes S_{k}\hookrightarrow \phi_{T_{00}}$ with those summands being of opposite signs. Note that $\delta[\chi_V\nu^{-\frac{k-1}{2}},\chi_V\nu^{\frac{k-3}{2}}]\times \delta[\rho\nu^{-\frac{a-1}{2}},\rho\nu^{\frac{a-1}{2}}]$ is an irreducible representation for all $\delta[\rho\nu^{-\frac{a-1}{2}},\rho\nu^{\frac{a-1}{2}}]$ appearing just above.
  Now we claim that the representation $\delta[\chi_V\nu^{-\frac{k-3}{2}},\chi_V\nu^{\frac{k-1}{2}}]\rtimes T_{00}$ is irreducible; this follows from \cite{Muic_generalized} cf.~Introduction. Thus, 
  \[\delta[\chi_V\nu^{-\frac{k-3}{2}},\chi_V\nu^{\frac{k-1}{2}}]\rtimes T_{00}\cong\delta[\chi_V\nu^{-\frac{k-1}{2}},\chi_V\nu^{\frac{k-3}{2}}]\rtimes T_{00}.\]
  Again, using intertwining operators and, again, the fact that $\delta[\chi_V\nu^{-\frac{k-1}{2}},\chi_V\nu^{\frac{k-3}{2}}]\times \delta[\rho\nu^{-\frac{a-1}{2}},\rho\nu^{\frac{a-1}{2}}]$ is irreducible we get that
  \[\delta[\chi_V\nu^{-\frac{k-3}{2}},\chi_V\nu^{\frac{k-1}{2}}]\rtimes T_0\hookrightarrow \delta[\chi_V\nu^{-\frac{k-1}{2}},\chi_V\nu^{\frac{k-3}{2}}]\times \prod \delta[\rho\nu^{-\frac{a-1}{2}},\rho\nu^{\frac{a-1}{2}}]\rtimes T_{00}.\]
  We conclude that each irreducible subrepresentation $\xi$ of $\delta[\chi_V\nu^{-\frac{k-3}{2}},\chi_V\nu^{\frac{k-1}{2}}]\rtimes T_0$ is a subrepresentation
  of a representation $\delta[\chi_V\nu^{-\frac{k-1}{2}},\chi_V\nu^{\frac{k-3}{2}}]\rtimes T',$ for some irreducible (tempered) subrepresentation of $\prod \delta[\rho\nu^{-\frac{a-1}{2}},\rho\nu^{\frac{a-1}{2}}]\rtimes T_{00}.$ But $\delta[\chi_V\nu^{-\frac{k-1}{2}},\chi_V\nu^{\frac{k-3}{2}}]\rtimes T'$ has a unique irreducible subrepresentation, namely it's Langlands quotient. Since all other subquotients (different from its Langlands quotient) of a standard representation $\delta[\chi_V\nu^{-\frac{k-3}{2}},\chi_V\nu^{\frac{k-1}{2}}]\rtimes T_0$ have to have a parameter smaller than the Langlands parameter, we see that $\delta[\chi_V\nu^{-\frac{k-3}{2}},\chi_V\nu^{\frac{k-1}{2}}]\rtimes T_0$ is necessarily irreducible.
  \smallskip
  From \eqref{T_1_embedding} we get 
  \[T_1\hookrightarrow \chi_V\nu^{\frac{k-1}{2}}\times \delta[\chi_V\nu^{-\frac{k-3}{2}},\chi_V\nu^{\frac{k-1}{2}}]\rtimes T_0,\]
  and, by Kudla's filtration, we get
  \[\theta_k(T_1)\hookrightarrow\widetilde{\Theta_k(T_1)}^{\eta}\hookrightarrow \chi_W\nu^{\frac{k-1}{2}}\times \delta[\chi_W\nu^{-\frac{k-3}{2}},\chi_V\nu^{\frac{k-1}{2}}]\rtimes \theta_k(T_0)\hookrightarrow \chi_W\nu^{\frac{k-1}{2}}\times \chi_W\nu^{\frac{k-1}{2}}\times \delta[\chi_W\nu^{-\frac{k-3}{2}},\chi_V\nu^{\frac{k-3}{2}}]\rtimes \theta_k(T_0).\]
  As $\chi_W\otimes S_{k-2}\hookrightarrow \phi_{\theta_k(T_0)},$ the representation $\delta[\chi_W\nu^{-\frac{k-3}{2}},\chi_V\nu^{\frac{k-3}{2}}]\rtimes \theta_k(T_0)$ is irreducible.
  It is easy to prove that the multiplicity of 
  \[\chi_W\nu^{\frac{k-1}{2}}\times \chi_W\nu^{\frac{k-1}{2}}\otimes\xi\]
  (for any $\xi$)  in $\mu^{*}(\chi_W\nu^{\frac{k-1}{2}}\times \delta[\chi_W\nu^{-\frac{k-3}{2}},\chi_V\nu^{\frac{k-1}{2}}]\rtimes \theta_k(T_0))$   equals one with, necessarily, $\xi=\delta[\chi_W\nu^{-\frac{k-3}{2}},\chi_V\nu^{\frac{k-3}{2}}]\rtimes \theta_k(T_0).$ We know, by Lemma 3.6. of \cite{Hanzer_conj_Muic_I}, that $D_{\chi_W\nu^{\frac{k-1}{2}}}(\theta_k(T_1))=\delta[\chi_W\nu^{-\frac{k-3}{2}},\chi_V\nu^{\frac{k-3}{2}}]\rtimes \theta_k(T_0)$ which proves the multiplicity claim.

  \smallskip

  We have
  \[R_{P_k}(\omega)\twoheadrightarrow R_{P_k}(\delta[\chi_V\nu^{-\frac{k-1}{2}},\chi_V\nu^{\frac{k-1}{2}}]\rtimes T_0)\otimes \Theta_k(T_1)\twoheadrightarrow \delta[\chi_V\nu^{-\frac{k-1}{2}},\chi_V\nu^{\frac{k-1}{2}}]\otimes T_0\otimes \Theta_k(T_1) \]
  so that 
  \[\Theta(\delta[\chi_V\nu^{-\frac{k-1}{2}},\chi_V\nu^{\frac{k-1}{2}}]\otimes T_0,R_{P_k}(\omega))\twoheadrightarrow \Theta_k(T_1).\]
  By Corollary 3.2 of \cite{Muic_Israel}, we have a following filtration of $\Theta(\delta[\chi_V\nu^{-\frac{k-1}{2}},\chi_V\nu^{\frac{k-1}{2}}]\otimes T_0,R_{P_k}(\omega)):$
  \[0\subset \Theta_0\subset \Theta(\delta[\chi_V\nu^{-\frac{k-1}{2}},\chi_V\nu^{\frac{k-1}{2}}]\otimes T_0,R_{P_k}(\omega)),\]
  with
  \begin{equation}
\label{es_0}
  \delta[\chi_W\nu^{-\frac{k-1}{2}},\chi_W\nu^{\frac{k-1}{2}}]\rtimes \Theta_k(T_0)\twoheadrightarrow\Theta_0
  \end{equation}
  and
  \begin{equation}
  \label{est_1}
  \delta[\chi_W\nu^{-\frac{k-1}{2}},\chi_W\nu^{\frac{k-3}{2}}]\rtimes \Theta_{k-2} (T_0)\twoheadrightarrow \Theta(\delta[\chi_V\nu^{-\frac{k-1}{2}},\chi_V\nu^{\frac{k-1}{2}}]\otimes T_0,R_{P_k}(\omega))/\Theta_0;
  \end{equation}
  note that $\Theta_{k-2} (T_0)=\theta_{k-2}(T_0)$ (by our general assumption on $T_l$). Also, $\Theta_k(T_0)=\theta_k(T_0).$ (In the L-parameter of $\theta_{k-2}(T_0)$  we have, as  the consecutive summands $m_{k-4}\chi_W\otimes S_{k-4}\oplus \chi_W\otimes S_k$ with opposite signs; here $m_{k-4}$ is an odd multiplicity). Then, we can write $\delta[\chi_W\nu^{-\frac{k-1}{2}},\chi_W\nu^{\frac{k-1}{2}}]\rtimes \Theta_k(T_0)=\theta_k(T_1)\oplus \theta_k(T_1)'.$

  \smallskip
  Now we analyze $\delta[\chi_W\nu^{-\frac{k-1}{2}},\chi_W\nu^{\frac{k-3}{2}}]\rtimes \Theta_{k-2} (T_0).$ Using the expression \eqref{T_0_embedding}, we have

  \[\prod \delta[\rho\chi_W\chi_V^{-1}\nu^{-\frac{a-1}{2}},\rho\chi_W\chi_V^{-1}\nu^{\frac{a-1}{2}}]\rtimes \theta_{k-2}(T_{00})\twoheadrightarrow \theta_{k-2}(T_0),\]
  so that, with the usual irreducibility arguments, we have
  \[\delta[\chi_W\nu^{-\frac{k-1}{2}},\chi_W\nu^{\frac{k-3}{2}}]\rtimes \theta_{k-2} (T_0)\hookrightarrow  \prod \delta[\rho\chi_W\chi_V^{-1}\nu^{-\frac{a-1}{2}},\rho\chi_W\chi_V^{-1}\nu^{\frac{a-1}{2}}]\times \delta[\chi_W\nu^{-\frac{k-1}{2}},\chi_W\nu^{\frac{k-3}{2}}]\rtimes \theta_{k-2}(T_{00}). \]
  In the L-parameter of $\theta_{k-2}(T_{00})$ we have, as a consecutive summands,
  $\chi_W\otimes S_{k-4}\oplus \chi_W\otimes S_{k}$ with opposite signs. Then, by
  \cite{Muic_generalized}, Introduction, we know that  $\delta[\chi_W\nu^{-\frac{k-1}{2}},\chi_W\nu^{\frac{k-3}{2}}]\rtimes \theta_{k-2}(T_{00})$ is reducible, and by Corollary 2.1 of \cite{Muic_positive}, we know that (in semisimplification)
  \[\delta[\chi_W\nu^{-\frac{k-3}{2}},\chi_W\nu^{\frac{k-1}{2}}]\rtimes \theta_{k-2}(T_{00})=\sigma_{temp}+ L(\delta[\chi_W\nu^{-\frac{k-3}{2}},\chi_W\nu^{\frac{k-1}{2}}];\theta_{k-2}(T_{00}))\]
  (indeed, the fact that only one tempered subquotient $\sigma_{temp}$ appears follows easily from (1) of \cite{Hanzer_conj_Muic_I}). The representation $L(\delta[\chi_W\nu^{-\frac{k-3}{2}},\chi_W\nu^{\frac{k-1}{2}}];\theta_{k-2}(T_{00}))$ is unitarizable, and each subquotient of $\prod \delta[\rho\chi_W\chi_V^{-1}\nu^{-\frac{a-1}{2}},\rho\chi_W\chi_V^{-1}\nu^{\frac{a-1}{2}}]\rtimes L(\delta[\chi_W\nu^{-\frac{k-3}{2}},\chi_W\nu^{\frac{k-1}{2}}];\theta_{k-2}(T_{00}))$ is a non-tempered representation. Thus, to estimate the contribution to $\Theta_k(T_1)$ by  \eqref{est_1}, it is enough to see which tempered subrepresentations of $ \prod \delta[\rho\chi_W\chi_V^{-1}\nu^{-\frac{a-1}{2}},\rho\chi_W\chi_V^{-1}\nu^{\frac{a-1}{2}}]\rtimes \sigma_{temp}$ contribute. We, analogously as above, see that $\delta[\chi_W\nu^{-\frac{k-1}{2}},\chi_W\nu^{\frac{k-3}{2}}]\rtimes \Theta_{k-2} (T_0)$ has at most one tempered subquotient, at that is $\theta_k(T_1).$
\smallskip

\smallskip
  We conclude the following: either $\Theta_k(T_1)$ is a length three representation, with the socle equal to $\theta_k(T_1)\oplus \theta_k(T_1)'$ and unique irreducible quotient $\theta_k(T_1),$ or, if in \eqref{es_0} only $\theta_k(T_1)'$ participates, $\Theta_k(T_1)$ is a length two. As we have shown above, the multiplicity of  $\theta_k(T_1)$ in $\Theta_k(T_1)$ is equal to one, so the latter occurs.

\smallskip

\noindent \textbf{The induction step}\\

We follow the same pattern as in the basis case. We have $T_l=\delta[\chi_V\nu^{-\frac{k-1}{2}},\chi_V\nu^{\frac{k-1}{2}}]^l\rtimes T_0=\delta[\chi_V\nu^{-\frac{k-1}{2}},\chi_V\nu^{\frac{k-1}{2}}]\rtimes T_{l-1}.$

\smallskip
Using the same irreducibility arguments as in the basis case, we have that
\[T_k\hookrightarrow (\chi_V\nu^{\frac{k-1}{2}})^l\times (\delta[\chi_V\nu^{-\frac{k-3}{2}},\chi_V\nu^{\frac{k-1}{2}}])^L\rtimes T_0\]
and 
\[\theta_k(T_l)\hookrightarrow \widetilde{\Theta_k(T_l)}^{\eta}\hookrightarrow (\chi_W\nu^{\frac{k-1}{2}})^l\times (\delta[\chi_W\nu^{-\frac{k-3}{2}},\chi_W\nu^{\frac{k-1}{2}}])^l\rtimes \theta_k(T_0).\]
Analogously as before, we prove that the highest derivative of $(\chi_W\nu^{\frac{k-1}{2}})^l\times (\delta[\chi_W\nu^{-\frac{k-3}{2}},\chi_W\nu^{\frac{k-1}{2}}])^L\rtimes \theta_k(T_0)$ is of order $2l,$ equals $\delta[\chi_W\nu^{-\frac{k-3}{2}},\chi_W\nu^{\frac{k-3}{2}}]^l\rtimes \theta_k(T_0)$ (an irreducible representations) and comes from $\theta_k(T_l);$ we conclude that the multiplicity of  $\theta_k(T_l)$ in $\Theta_k(T_l)$ equals one. Again, we have $\delta[\chi_W\nu^{-\frac{k-1}{2}},\chi_W\nu^{\frac{k-1}{2}}]^l\rtimes \theta_k(T_0)=\theta_k(T_l)\oplus \theta_k(T_l)'.$

\smallskip

Now we analyze the filtration of $\Theta(\delta[\chi_V\nu^{-\frac{k-1}{2}},\chi_V\nu^{\frac{k-1}{2}}]\otimes T_{l-1},R_{P_k}(\omega)).$ Again, this is two-step filtration with
\[\delta[\chi_W\nu^{-\frac{k-1}{2}},\chi_W\nu^{\frac{k-1}{2}}]\rtimes \Theta_k(T_{l-1})\twoheadrightarrow \Theta_0 \]
and
\[\delta[\chi_W\nu^{-\frac{k-1}{2}},\chi_W\nu^{\frac{k-3}{2}}]\rtimes \Theta_{k-2}(T_{l-1})\twoheadrightarrow \Theta(\delta[\chi_V\nu^{-\frac{k-1}{2}},\chi_V\nu^{\frac{k-1}{2}}]\otimes T_{l-1},R_{P_k}(\omega))/\Theta_0.\]

By the inductive assumption, $\Theta_k(T_{l-1})$ is length two representation,
 but then again $\delta[\chi_W\nu^{-\frac{k-1}{2}},\chi_W\nu^{\frac{k-1}{2}}]\rtimes \Theta_k(T_{l-1})$ is again length two representation with the subrepresentation $\theta_k(T_l)'$ and the quotient $\theta_k(T_l).$
 By our initial assumption, $\Theta_{k-2}(T_{l-1})=\theta_{k-2}(T_{l-1})=\delta[\chi_W\nu^{-\frac{k-1}{2}},\chi_W\nu^{\frac{k-1}{2}}]^{l-1}\rtimes \theta_{k-2}(T_0).$ Since we know that $\delta[\chi_W\nu^{-\frac{k-1}{2}},\chi_W\nu^{\frac{k-3}{2}}]\rtimes \theta_{k-2}(T_0)$ is a length-two representation, we see that among all the subquotients of $\delta[\chi_W\nu^{-\frac{k-1}{2}},\chi_W\nu^{\frac{k-3}{2}}]\rtimes \Theta_{k-2}(T_{l-1})$ only $\theta_k(T_l)$ can participate in $\Theta_k(T_l).$ Now, the multiplicity one with which $\theta_k(T_l)$ participates in $\Theta_k(T_l)$ finishes the argument.

 Now, let $T$ be any tempered representation with $\Theta_k(T)\neq 0$ and the multiplicity of $\chi_V\otimes S_{k-2}$ in $\phi_T$ is $2m+1,$ $m\ge 1.$
 Since $T=\delta[\chi_V\nu^{-\frac{k-3}{2}},\chi_V\nu^{\frac{k-3}{2}}]^m\rtimes T',$ where now $T'$ satisfies our initial assumption, Kudla's filtration gives
 \[\delta[\chi_W\nu^{-\frac{k-3}{2}},\chi_W\nu^{\frac{k-3}{2}}]^m\rtimes \Theta_k(T')\twoheadrightarrow \Theta_k(T).\]
 Since we now that $\Theta_k(T)$ is necessarily reducible, and we have just proved that $\Theta_k(T')$ is of length two, the claim of the Proposition holds even in this general case.
 \end{proof}
\subsection{$k=1.$}
We prove that in this case, Proposition \ref{structure_big_theta_k3} is also verbatim true.

In this case, we cannot use the trick of the previous case which enabled us to prove that the multiplicity of $\theta_k(T)$ in $\Theta_k(T)$ equals one, but we shall rely on results of Opdam and Solleveld \cite{Opdam_Sol_extensions_tempered}.

First, we will assume that the L-parameter of  $T$ is multiplicity free, except that $\chi_V\otimes S_1$ appears with multiplicity $2l+1,\;l\ge 1.$
Thus $T=T_l=\chi_V\nu^0\rtimes T_{l-1}=(\chi_V\nu^0)^l\rtimes T_0,$ where $T_0$ is a discrete series representation.
\bigskip

\smallskip
\noindent \textbf{The basis of the induction}\\ 
Thus, $T=T_1=\nu^0\rtimes T_0,$ where $T_0$ is a discrete series representation.
We can argue as in the previous case that 
\[\Theta(\chi_V\nu^0\otimes T_0,R_{P_1}(\omega))\twoheadrightarrow \Theta_1(T_1),\]
where $\Theta(\nu^0\otimes T_0,R_{P_1}(\omega))$ has a two-step filtration
\[0\subset \Theta_0\subset \Theta(\nu^0\otimes T_0,R_{P_1}(\omega))\]
with
\[\chi_W\nu^{0}\rtimes \Theta_1(T_0)\twoheadrightarrow \Theta_0\]
and
\[\Theta_{–1}(T_0)\twoheadrightarrow \Theta(\nu^0\otimes T_0,R_{P_1}(\omega))/\Theta_0.\]
 We know by Corollary 3.9 of \cite{Hanzer_conj_Muic_I} that $\Theta_{–1}(T_0)=\theta_{-1}(T_0)=\theta_1(T_1).$ Again, we denote
\[\chi_W\nu^{0}\rtimes \Theta_1(T_0)=\chi_W\nu^{0}\rtimes \theta_1(T_0)=\theta_1(T_1)\oplus \theta_1(T_1)'. \]
As in the case of $k\ge 3,$ this gives us two possibilities: either $\Theta_1(T_1)$ is of length three or  the length is two. We must prove that the length is equal to two in a different fashion than in the previous case.  Obviously, it would be enough to prove that the multiplicity of $\theta_1(T_1)$ in $\Theta_1(T_1)$ is one, but this follows from the fact that $\Ext^1(\theta_1(T_1),\theta_1(T_1))=\{0\},$ which can be calculated from \cite{Opdam_Sol_extensions_tempered}. Unfortunately, the triviality of the $\Ext^{1}$ groups does not hold for  $\theta_1(T_l)$ for larger $l$'s. 

\smallskip
\noindent \textbf{The inductive step}\\ 
Let $T=T_l=\chi_V\nu^0\rtimes T_{l-1}=(\chi_V\nu^0)^l\rtimes T_0.$ We have $(\chi_W\nu^0)^l\rtimes \theta_1(T_0)=\theta_1(T_l)\oplus\theta_1(T_l)'.$  The inductive assumption is that $\Theta_1(T_{l-1})$ is of length two with the irreducible subrepresentation $\theta_1(T_{l-1})'$ and the quotient $\theta_1(T_{l-1}).$ 
Similarly as in the basis case, from the  filtration of $\Theta(\chi_V\nu^0\otimes T_{l-1}, R_{P_1}(\omega_{n,m}))$ we know that  the length of $\Theta_1(T_l)$ is two or three (we recall that  $T_l$ is a representation of $G_n$ and $\theta_1(T_l)$ of $H_m$).
Using similar arguments as in the end of the  proof of Proposition 3.12. of \cite{Hanzer_conj_Muic_I} (case $l(T)=1$ there), we estimate $R_{P_1'}(\Theta_1(T_l))_{\chi_W\nu^0}$ using $R_{P_1}(T_l))_{\chi_V\nu^0}$ and get that  the length of $\Theta_1(T_l)$ is necessarily two. Now we can finish the argument for general tempered representation $T$ (so that $T_0$ is not necessarily a discrete series representation) similarly to the case $k\ge 3.$

\bibliographystyle{amsplain}
\bibliography{big_theta}
\end{document}